\documentclass[11pt,a4paper,reqno]{amsart}
\usepackage[margin=25mm,headheight=14pt]{geometry}
\usepackage[T1]{fontenc}
\usepackage{lmodern,mathtools,amssymb,microtype}
\usepackage{enumitem,graphicx,bm}
\usepackage[mathscr]{euscript}
\usepackage[dvipsnames]{xcolor}
\IfFileExists{dsfont.sty}{\usepackage{dsfont}}{}
\IfFileExists{bbm.sty}{\usepackage{bbm}}{}
\IfFileExists{ulem.sty}{\usepackage[normalem]{ulem}}{}
\usepackage[hidelinks,bookmarksnumbered]{hyperref}
\newcommand{\R}{\mathbb R}

\newcommand{\D}{\mathrm{d}}

\newcommand{\tr}[1]{\operatorname{Tr}\left( {#1} \right)}

\def\br#1\er{\textcolor{red}{#1}}
\def\bb#1\eb{\textcolor{blue}{#1}}
\def\bo#1\eo{\textcolor{orange}{#1}}

\newtheorem{prop}{Proposition}[section]
\newtheorem{cor}[prop]{Corollary}
\newtheorem{lem}[prop]{Lemma}
\newtheorem{theor}[prop]{Theorem}

\theoremstyle{definition}
\newtheorem{defi}[prop]{Definition}
\newtheorem{ex}[prop]{Example}
\theoremstyle{remark}

\newcommand{\Ric}{\operatorname{Ric}}
\newcommand{\IntOp}{\mathcal I}
\newcommand{\res}{\mathcal R}
\newcommand{\pt}{\partial_t}
\newcommand{\ps}{\partial_s}
\newcommand{\vy}{\bar\partial}
\newcommand{\norm}[1]{\left\lVert #1\right\rVert_{N,r}}

\title[The Ricci--Schur problem and Einstein Finsler metrics]
  {The Ricci--Schur Problem and Spherically\\ Symmetric Einstein Finsler Metrics}

\author{Sjors Heefer}
\address{Sjors Heefer\\ Department of Mathematics and Computer Science, Eindhoven University of Technology, Eindhoven, The Netherlands}
\email{s.j.heefer@tue.nl}

\author{Fidel F. Villase\~nor}
\address{Fidel F. Villase\~nor\\ Department of Mathematics, University of Castilla-La Mancha, Ciudad Real, Spain}
\email{fidel.fernandez@uclm.es}

\author{Andrea Fuster}
\address{Andrea Fuster\\ Department of Mathematics and Computer Science, Eindhoven University of Technology, Eindhoven, The Netherlands}
\email{a.fuster@tue.nl}

\subjclass[2020]{Primary 53B40; Secondary 53C60, 53C25}
\keywords{Finsler geometry, Einstein metrics, Schur lemma, spherical symmetry, prescribed Ricci curvature}
\hypersetup{
  pdftitle={The Ricci--Schur Problem and Spherically Symmetric Einstein Finsler Metrics},
  pdfauthor={Sjors Heefer, Fidel F. Villase\~nor, Andrea Fuster}
}

\begin{document}
\begin{abstract}
The classical Ricci--Schur lemma states that the Einstein coefficient
of a connected Riemannian Einstein manifold of dimension at least
three is constant. We give a negative answer to the longstanding
question of whether this conclusion extends to Finsler geometry,
even for reversible real-analytic metrics that are strongly convex
on the entire slit tangent bundle. More precisely, we establish
a local classification of reversible real-analytic spherically
symmetric Einstein Finsler metrics in dimension three. The Einstein
coefficient can be prescribed as an arbitrary real-analytic function
of the squared distance from the centre and determines the metric
uniquely up to a centre-preserving local isometry. This also settles a second open question in the literature: a regular three-dimensional Einstein Finsler metric need not have constant flag curvature. Nevertheless, in the class considered here, constant Einstein coefficients correspond precisely to Riemannian metrics of constant curvature. The proof exploits a triangular structure of the Einstein
equation to construct a unique formal power series solution,
whose convergence is then established by elementary coefficient
estimates.
\end{abstract}
\maketitle

\section{Introduction}

On a connected Riemannian manifold of dimension at least three, the
Einstein equation $R_{ij}=\lambda(x)g_{ij}$ forces $\lambda$ to be
constant. This is the classical Ricci--Schur lemma. Does the same hold for Finsler metrics? Bao and
Robles~\cite[p.~216]{br} recorded this question in 2004 and proved
the Ricci--Schur lemma for Randers metrics. The question was taken
up again by Sadeghzadeh, Razavi and Rezaei~\cite[p.~312]{srr}.
The lemma was subsequently established for polynomial
$(\alpha,\beta)$-metrics~\cite{cst} and Berwald metrics~\cite{dky}. More recently, Villase\~nor~\cite{vill} proved the lemma for all
weakly Landsberg metrics.

In~\cite{hvf}, we constructed conic counterexamples of Randers type
in every dimension $n\ge3$. In the positive-definite case, the domain
of each metric omits just one ray in each slit tangent space. This
leaves open whether the Einstein coefficient $\lambda$ must be constant
when the metric is regular on the entire slit
tangent bundle.

The Ricci curvature of spherically symmetric Finsler metrics
has been studied in~\cite{mz,ssu}. In particular, Mo and
Zhou~\cite[Proposition~5.2 and Remark~5.3]{mz} derived the
Einstein equation for such metrics and suggested that it
might provide a means of establishing the Ricci--Schur lemma in that setting.

The opposite turns out to be true. In fact, we show that in dimension three, every real-analytic radial
function can locally be realized as the Einstein coefficient of a
reversible, real-analytic, spherically symmetric Finsler metric.

\begin{theor}\label{main}
Let $\Lambda$ be real-analytic on an open interval containing zero.
There exists a reversible, real-analytic, spherically symmetric
Finsler metric $F$ on a ball $B_\rho(0)\subset\R^3$, strongly convex
on the entire slit tangent bundle, such that the induced distance function satisfies $d_F(0,x)=|x|$ and
\begin{equation}\label{goal}
 \Ric(x,y)=\Lambda(|x|^2)F(x,y)^2
 \qquad (|x|<\rho,\ y\ne0).
\end{equation}
Any two such metrics agree near the origin.

Consequently, up to a centre-preserving local isometry, reversible
real-analytic spherically symmetric Einstein Finsler metrics in
dimension three are classified locally by their Einstein coefficient
as a function of the squared distance from the centre.
\end{theor}

In particular, the Ricci--Schur lemma fails even for
reversible, real-analytic, spherically symmetric Finsler metrics
in dimension three. Taking $\Lambda(\xi)=\xi$ gives an example
satisfying $\operatorname{Ric} = |x|^2F^2$, or equivalently, $R_{ij}=|x|^2g_{ij}$. 

This also answers a second open question in the literature
(cf.~\cite[pp.~242--243]{br}): a regular three-dimensional Einstein
Finsler metric need not have constant flag curvature,
even if it is reversible and real-analytic.

A more subtle question is whether every regular three-dimensional
Einstein Finsler metric with constant Einstein coefficient
necessarily has constant flag curvature. Counterexamples
among almost regular Finsler metrics were constructed by
Huang~\cite{huang} and Cheng and Shen~\cite{cs}.
To the best of our knowledge, the question remains open
for regular Finsler metrics.

Within the class considered in the present article,
uniqueness yields the following rigidity result.

\begin{cor}\label{spaceforms}
The metric of Theorem~\ref{main} is Riemannian near the origin if
and only if $\Lambda$ is constant near zero. In that case its
sectional curvature is $\Lambda(0)/2$.
\end{cor}

The reversibility assumption is essential here. Indeed, Mo and
Zhou~\cite[Example~6.5]{mz} constructed a nonreversible,
real-analytic, spherically symmetric, non-Riemannian Finsler
metric of constant negative flag curvature defined near the
origin. 

The proof of Theorem~\ref{main} relies on expressing the metric
in terms of a real-analytic function of two variables, namely
the squared lengths of the components of $x$ parallel and
perpendicular to $y$. The key observation is that, by assigning
different weights to these variables, the Einstein equation
gives rise to a triangular system of equations for the Taylor
coefficients of this function. Each coefficient is determined
uniquely by the prescribed Einstein coefficient and coefficients of
strictly lower weight. In particular, no compatibility conditions
arise on the Einstein coefficient. Convergence of the resulting formal
power series is established by elementary coefficient estimates.

\section{Geometric preliminaries}

\subsection{The geodesic spray and Ricci curvature}

We follow the conventions of Heefer~\cite[Chapters~1--2]{heefer}, restricted to the positive-definite case. In particular, affinely parameterized
geodesics satisfy $\ddot x+G=0$, and $\Ric$ is homogeneous of degree
two in the velocity.

Let $M\subset\R^3$ be open. We identify the tangent bundle
$TM$ with $M\times\R^3$ and denote its elements by $(x,y)$.
The subset of $TM$ consisting of those $(x,y)$ with $y\ne0$
is called the slit tangent bundle. In Cartesian coordinates
we write
\begin{equation}
 \partial_i=\frac{\partial}{\partial x^i},\qquad
 \vy_i=\frac{\partial}{\partial y^i}.
\end{equation}
Repeated indices are summed from 1 to 3. We lower indices on
$x$ and $y$ using the standard Euclidean inner product.

\begin{defi}
A Finsler metric on $M$ is a function $F:TM\to[0,\infty)$
that is positively homogeneous of degree one in $y$, smooth
and positive on the slit tangent bundle, and whose fundamental
tensor
\begin{equation}
 g_{ij}=\tfrac12\vy_i\vy_j F^2
\end{equation}
is positive definite there. We call $L=F^2$ the associated
Finsler Lagrangian.

A Finsler metric is called reversible if $F(x,-y)=F(x,y)$
and real-analytic if it is real-analytic on the slit tangent
bundle.
\end{defi}
Write $y=\dot x$ along a curve. The equation for affinely parameterized geodesics is
\begin{equation}
 \ddot x^i+G^i=0,\qquad
 G^i=\tfrac12 g^{ij}(y^k\partial_k\vy_j L-\partial_j L),
\end{equation}
where $(g^{ij})$ is the inverse of $(g_{ij})$. The nonlinear connection and the horizontal derivative are
\begin{equation}
 N^j{}_i=\tfrac12\vy_i G^j,\qquad
 \delta_i=\partial_i-N^j{}_i\vy_j .
\end{equation}
Euler's theorem gives $y^iN^j{}_i=G^j$. Consequently, along an affinely parameterized geodesic, any scalar $f(x,y)$ satisfies
\begin{equation}\label{dot}
 \dot f=y^i\delta_i f=y^i\partial_i f-G^i\vy_i f,
\end{equation}
where $\dot f = \D f/\D\sigma$ denotes differentiation of $f$ with respect to the affine parameter.
\begin{defi}
We set
\begin{equation}\label{def:curvatures}
 R^k{}_{ij}=\delta_iN^k{}_j-\delta_jN^k{}_i,\quad
 \Ric=R^i{}_{ij} y^j,\quad R_{ij}=\tfrac12\vy_i\vy_j\Ric.
\end{equation}
A Finsler metric is called Einstein if
\begin{align}
    \Ric=\lambda(x)L.
\end{align}
\end{defi}
Differentiating this condition twice gives $R_{ij}=\lambda(x)g_{ij}$. Conversely, contracting the latter with $y^iy^j$ and using degree-two homogeneity recovers the scalar equation. Hence both are equivalent ways of expressing the Einstein property.

\begin{lem}\label{tracelemma}
Along an affinely parameterized geodesic,
\begin{equation}\label{trace}
 \Ric=\partial_iG^i-\frac{\D}{\D\sigma}\tr{N}-\tr{N^2}.
\end{equation}
\end{lem}
\begin{proof}
From \eqref{def:curvatures}, we have
\begin{align}
    \Ric= y^j\delta_i N^i{}_j - y^j\delta_j N^i{}_i.
\end{align}
For the first term, use $y^jN^i{}_j=G^i$ and $\delta_i y^j=-N^j{}_i$ to obtain
\begin{equation}
 y^j\delta_i N^i{}_j=\delta_iG^i+N^j{}_iN^i{}_j
 =\partial_iG^i-N^j{}_iN^i{}_j = \partial_iG^i-\tr{N^2}.
\end{equation}
The remaining term $-y^j\delta_j N^i{}_i$ equals $-\frac{d}{d\sigma}\tr{N}$ by \eqref{dot}.
\end{proof}

\subsection{Radial coordinates and spherical symmetry}

A Finsler metric on a ball about the origin in $\R^3$ is called
spherically symmetric if $F(Ax,Ay)=F(x,y)$ for all $A\in SO(3)$.
This implies invariance under the full orthogonal group $O(3)$.
Indeed, for any $A\in O(3)$ with $\det A=-1$, let $B$ be the
reflection in a plane containing $x$ and $y$. Then $AB\in SO(3)$, and $x,y$ are both invariant under $B$, so $F(Ax,Ay)=F(ABx,ABy)=F(x,y)$.
\begin{lem}\label{radial}
For every reversible real-analytic spherically symmetric
Finsler metric near the origin, the distance from the origin
is given by
\begin{equation}\label{radialdistance}
 d_F(0,re)=\int_0^r F(te,e)\,dt
\end{equation}
for every Euclidean unit vector $e$ and sufficiently small
$r\ge0$. Moreover, there exists a real-analytic change of
coordinates that fixes the origin, preserves spherical
symmetry and puts the metric in a form such that
\begin{equation}\label{dist}
 d_F(0,x)=|x|.
\end{equation}
\end{lem}
\begin{proof}
For a Euclidean unit vector $e$, put
\[
 R(r)=\int_0^r F(te,e)\,dt.
\]
The integrand is real-analytic near $t=0$ and, by spherical
symmetry, independent of $e$. Moreover, spherical symmetry
and reversibility give
$F(-te,e)=F(te,-e)=F(te,e)$.
Thus $R$ is odd and real-analytic, with $R'(0)>0$.

We first show that $d_F(0,x)=R(|x|)$ near the origin. For $x\ne0$, let $e=x/|x|$ and let $A$ be the rotation by $\pi$ about the axis spanned by $e$. Then $R'(|x|) = F(x,e)$ and
$(y+Ay)/2=(e\cdot y)e$, and hence  reversibility, convexity and
spherical symmetry give
\[
 R'(|x|)|e\cdot y|
 =F\left(x,\frac{y+Ay}{2}\right)
 \le\frac12\big(F(x,y)+F(x,Ay)\big)
 =F(x,y).
\]
Since $e\cdot y=\D|x|/\D\sigma$ along a curve with
velocity $y$, integration of this inequality shows that
every curve from the origin to $x$ contained in the
coordinate ball has Finsler length at least $R(|x|)$.
The radial curve from the origin to $x$ has length exactly
$R(|x|)$ by definition of $R$. A curve leaving the
coordinate ball already has length at least $R$ evaluated
at its radius before leaving. Hence
\begin{equation}
 d_F(0,x)=R(|x|).
\end{equation}

Finally, since $R$ is odd and real-analytic, the quotient
$R(r)/r$ is real-analytic in $r^2$. Therefore the map
\[
 x\longmapsto X=\frac{R(|x|)}{|x|}x
\]
extends analytically to the origin with $X(0)=0$.
Its Jacobian at the origin is $R'(0)I$, which is invertible,
so it defines a real-analytic local change of coordinates.
Moreover, it commutes with every orthogonal transformation
and therefore preserves spherical symmetry.

Let $\widetilde F$ denote the metric in the new coordinates.
By construction,
\[
 d_{\widetilde F}(0,X)=d_F(0,x)=R(|x|)=|X|,
\]
completing the proof.
\end{proof}

\begin{defi}
    For $y\ne0$, write $x=x_\parallel+x_\perp$, where
$x_\parallel=(x\cdot y)y/|y|^2$ and $x_\perp$ is orthogonal to $y$.
Let
\begin{equation}\label{ws}
 s=|x_\parallel|^2=\frac{(x\cdot y)^2}{|y|^2},\qquad t=|x_\perp|^2=|x|^2-s
\end{equation}
be the squared lengths of the components of $x$ parallel and
perpendicular to $y$, respectively.
\end{defi}

\begin{lem}\label{profile}
Every reversible real-analytic spherically symmetric Finsler metric satisfying~\eqref{dist} can be written near the origin as
\begin{equation}\label{metric}
 F(x,y)=|y|\phi(t,s),\qquad \phi(t,s)=1+tH(t,s),
\end{equation}
where $H$ is real-analytic near $(0,0)$ and unique after restriction
to a sufficiently small neighborhood.

Conversely, for every real-analytic $H$ near $(0,0)$,
formula~\eqref{metric} defines a reversible real-analytic
spherically symmetric Finsler metric satisfying~\eqref{dist}
on the ball $B_\rho(0)\subset\R^3$ for some $\rho>0$.
\end{lem}
\begin{proof}
Let $e_1,e_2$ be the first two coordinate vectors and set
$f(\xi,\eta)=F(\xi e_1+\eta e_2,e_1)$. Reflection in $e_2^\perp$
shows that $f$ is even in $\eta$. Reflection in $e_1^\perp$
and reversibility show that it is also even in $\xi$.
Its Taylor series therefore contains only even powers of
$\xi$ and $\eta$, so we may write
$f(\xi,\eta)=\phi(\eta^2,\xi^2)$ with $\phi$ real-analytic
near $(0,0)$.

For arbitrary $x,y$ with $y\ne0$, choose an orthogonal
transformation $A$ such that $Ay=|y|e_1$ and
$Ax=\xi e_1+\eta e_2$. Then $\xi^2=s$ and $\eta^2=t$,
so by spherical symmetry and homogeneity,
\[
 F(x,y)=|y|F(\xi e_1+\eta e_2,e_1)
 =|y|f(\xi,\eta)=|y|\phi(t,s).
\]
Differentiating \eqref{radialdistance} with respect to $r$
and using \eqref{dist}, we obtain $1=F(re,e)=\phi(0,r^2)$.
Hence $\phi(0,s)=1$ for small $s\ge0$ and therefore
for all $s$ near zero by analyticity. Thus every term in the Taylor series of $\phi-1$ contains
a factor $t$, and we may write $\phi=1+tH$ with $H$ real-analytic
near $(0,0)$. 

To prove uniqueness, suppose that $H$ and $\widetilde H$ give
the same Finsler metric. For every sufficiently small pair
$t,s>0$, we may choose $x=\sqrt{s}\,e_1+\sqrt{t}\,e_2$ and
$y=e_1$. Then
\[
 1+tH(t,s)=1+t\widetilde H(t,s).
\]
Since $t>0$, it follows that $H(t,s)=\widetilde H(t,s)$.
By real analyticity, the two functions therefore agree on
a neighborhood of $(0,0)$.

Conversely, let $H$ be real-analytic near $(0,0)$.
Since $0\le t,s\le |x|^2$, we may obtain an open ball around the origin in $\R^3$ such that $H$ is real-analytic for all $t,s$ obtained from $x$ in this ball and $y\neq 0$. By shrinking the ball if necessary, we can ensure furthermore that $\phi>0$ in the ball, since $\phi(0,0)=1$. The resulting $F$ given by ~\eqref{metric} is then real-analytic for all $y\ne0$, as a composition of real-analytic functions. Spherical symmetry, reversibility and positive homogeneity are immediate.

It remains to show that the fundamental tensor is positive
definite. Since $F(0,y)=|y|$, we have $g_{ij}(0,y)=\delta_{ij}$
for every $y\ne0$. In particular,
\[
 g_{ij}(0,y)\zeta^i\zeta^j=1
 \qquad (|y|=|\zeta|=1).
\]
By continuity of $g_{ij}$ and compactness of
$\mathbb S^2\times\mathbb S^2$, we may shrink the ball further, obtaining $\rho>0$ such that
\[
 g_{ij}(x,y)\zeta^i\zeta^j>0
\]
for all $|x|<\rho$ and all unit vectors $y,\zeta$.
Since $g_{ij}$ is homogeneous of degree zero in $y$, this
implies that $g_{ij}(x,y)$ is positive definite for every
$|x|<\rho$ and $y\ne0$.
Finally, since $F(re,e)=\phi(0,r^2)=1$ for every Euclidean
unit vector $e$, \eqref{dist} follows from \eqref{radialdistance}.
\end{proof}

\section{Reduction to a scalar curvature equation}
\subsection{The geodesic spray}
Our next objective is to find an expression for the Ricci scalar for a metric of the form of Lemma \ref{profile}. We introduce the following auxiliary quantity
\begin{equation}\label{h}
 u=\pt\phi-\ps\phi=H+t(\pt H-\ps H).
\end{equation}
\begin{lem}\label{spraylemma}
The canonical spray of \eqref{metric} has the form
\begin{equation}\label{spray}
 G=2|y|^2\big(a\,x_\perp+b\,x_\parallel\big)=2\big[|y|^2ax+(x\cdot y)(b-a)y\big],
\end{equation}
where the coefficients $a,b$ depend only on $(t,s)$. Near $(t,s)=(0,0)$, they are real-analytic and given by
\begin{align}
 a&=-\frac{t\ps H+2u+2s\ps u}{D},\label{a}\\
 b&=\frac{t\ps H+2tau}{\phi},\label{b}
\end{align}
with 
\begin{equation}\label{K}
 D=\phi+2(s-t)u+4st(\pt u-\ps u).
\end{equation}
\end{lem}
\begin{proof}
By the spray formula, $G$ is real-analytic on the slit tangent
bundle. Moreover, spherical symmetry, reversibility and homogeneity
give
\begin{equation}\label{eq:properties}
 G(Ax,Ay)=AG(x,y),\qquad
 G(x,-y)=G(x,y),\qquad
 G(x,\mu y)=\mu^2G(x,y)
\end{equation}
for all $A\in O(3)$ and $\mu>0$.  We will refer to the first property as equivariance of $G$.

We now proceed in a way that is very similar to the start of the proof of Lemma \ref{profile}. Let $e_1,e_2,e_3$ be the standard coordinate vectors and write
\[
 G(\xi e_1+\eta e_2,e_1)
 =P(\xi,\eta)e_1+Q(\xi,\eta)e_2+T(\xi,\eta)e_3,
\]
where $P,Q,T$ are real-analytic near $(0,0)$.
Reflection in $e_3^\perp$ leaves both $e_1$ and $e_2$ and hence also $\xi e_1+\eta e_2$ invariant, while it maps $e_3$ to $-e_3$. Equivariance of $G$ under this reflection thus implies that $T=0$.

Reflection in $e_2^\perp$ gives
\[
 P(\xi,-\eta)=P(\xi,\eta),\qquad
 Q(\xi,-\eta)=-Q(\xi,\eta).
\]
Similarly, reflection in $e_1^\perp$, together with reversibility,
gives
\[
 P(-\xi,\eta)=-P(\xi,\eta),\qquad
 Q(-\xi,\eta)=Q(\xi,\eta).
\]
The convergent Taylor series of $P$ thus contains only odd powers of $\xi$ and even powers of $\eta$, and vice versa for $Q$, and we may write
\[
 P(\xi,\eta)=2\xi\,b(\eta^2,\xi^2),\qquad
 Q(\xi,\eta)=2\eta\,a(\eta^2,\xi^2),
\]
where $a,b$ are real-analytic near $(0,0)$.

For arbitrary $x,y$ with $y\ne0$, choose again an orthogonal
transformation $A$ such that $Ay=|y|e_1$ and
$Ax=\xi e_1+\eta e_2$. Then $\xi^2=s$, $\eta^2=t$, as before, and
\[
 Ax_\parallel=\xi e_1,\qquad
 Ax_\perp=\eta e_2.
\]
By equivariance and homogeneity,
\begin{align}
 AG(x,y)
 &=G(Ax,Ay)\\
 &=|y|^2G(\xi e_1+\eta e_2,e_1)\\
 &=2|y|^2\big(b(t,s)\xi e_1+a(t,s)\eta e_2\big)\\
 &=2|y|^2 A\big(a(t,s)x_\perp+b(t,s)x_\parallel\big).
\end{align}
Applying $A^{-1}$ establishes \eqref{spray}.

It remains to show that the coefficients $a,b$ are given by
\eqref{a} and \eqref{b}. We establish both identities first
for sufficiently small $t,s>0$ and then use an analyticity
argument to extend them to a neighborhood of $(0,0)$. Using $\dot x=y$ and $\dot y=-G$ along an affinely parameterized geodesic, we obtain
\begin{equation}
 \frac{\D |y|}{\D\sigma}=-2|y|(x\cdot y)b,\qquad
 \frac{\D(x\cdot y)}{\D\sigma}=|y|^2(1-2ta-2sb). \label{eq:recal}
\end{equation}
Differentiating $s=(x\cdot y)^2/|y|^2$ and using
$\dot t+\dot s=2(x\cdot y)$, we obtain
\begin{equation}
 \dot s=2(x\cdot y)(1-2ta),\qquad
 \dot t=4(x\cdot y)ta.
\end{equation}
In particular, the chain rule for any function $f(t,s)$
becomes
\begin{equation}\label{chain}
 \dot f=2(x\cdot y)\big[\ps f+2ta(\pt f-\ps f)\big].
\end{equation}

\emph{Conservation of speed.}
Along an affinely parameterized geodesic, $F=|y|\phi$
is constant. Differentiating $|y|\phi$ and using
\eqref{chain}, \eqref{h} and $\ps\phi=t\ps H$, we obtain
\begin{equation}
 0=2|y|(x\cdot y)\big(-b\phi+t\ps H+2tau\big).
\end{equation}
For $s>0$ we have $x\cdot y\ne0$, so division by
$2|y|(x\cdot y)$ gives \eqref{b}.

\emph{Conservation of angular momentum.}
Since $F$ is constant along affinely parameterized geodesics,
the Euler--Lagrange equation for $L=F^2$ reduces to
$\frac{\D}{\D\sigma}\vy_i F=\partial_i F$.
By \eqref{metric}, $F$ depends on $x$ and $y$ only through
$|x|^2$, $|y|^2$ and $x\cdot y$. Recalling that indices are
raised and lowered using the standard Euclidean metric on
$\R^3$, the chain rule then gives
\begin{equation}
 x_i\partial_j F-x_j\partial_i F
 +y_i\vy_j F-y_j\vy_i F=0.
\end{equation}
By the Euler--Lagrange equation, the left-hand side is the
derivative of the angular momentum component
$x_i\vy_j F-x_j\vy_i F$, which is therefore constant along
the geodesic.

Differentiating $s=(x\cdot y)^2/|y|^2$ with respect to $y^i$
and using $t=|x|^2-s$ gives
\begin{equation}\label{vertical}
 \vy_i s=\frac{2(x\cdot y)}{|y|^2}
 \left(x_i-\frac{x\cdot y}{|y|^2}y_i\right),\qquad
 \vy_i t=-\vy_i s.
\end{equation}
Since $u=\pt\phi-\ps\phi$, we obtain
\begin{equation}
 \vy_i F=\frac{\phi}{|y|}y_i-\frac{2(x\cdot y)u}{|y|}
 \left(x_i-\frac{x\cdot y}{|y|^2}y_i\right).
\end{equation}
Setting $J=\phi+2su$, we consequently have
\begin{equation}
 x_i\vy_j F-x_j\vy_i F
 =\frac{J}{|y|}(x_i y_j-x_j y_i).
\end{equation}
Since each angular momentum component is conserved,
so is the sum of their squares,
\begin{equation}
 \sum_{i<j}(x_i\vy_j F-x_j\vy_i F)^2
 =\frac{J^2}{|y|^2}
 \left(|x|^2|y|^2-(x\cdot y)^2\right)=tJ^2.
\end{equation}
By \eqref{chain},
\begin{equation}
 0=\frac{\D}{\D\sigma}(tJ^2)
 =4(x\cdot y)tJ
 \big[a(J+2t(\pt J-\ps J))+\ps J\big].
\end{equation}
Since $J(0,0)=1$, we may divide by $4(x\cdot y)tJ$
whenever $t,s>0$ are sufficiently small, and consequently
\begin{equation}\label{temp14}
 a\big[J+2t(\pt J-\ps J)\big]=-\ps J.
\end{equation}
Using \eqref{h} and the definition of $J$, we obtain
\begin{align}
 J+2t(\pt J-\ps J)
 &=\phi+2(s-t)u+4st(\pt u-\ps u)=D,\notag\\
 \ps J&=t\ps H+2u+2s\ps u.
\end{align}
Thus, by \eqref{temp14}, $aD=-(t\ps H+2u+2s\ps u)$,
proving \eqref{a}.

We have thus established \eqref{a} and \eqref{b} for all
sufficiently small $t,s>0$. Since $\phi(0,0)=D(0,0)=1$,
the right-hand sides of \eqref{a} and \eqref{b} are
real-analytic near $(0,0)$, as are the left-hand sides.
Therefore \eqref{a} and \eqref{b} hold on a neighborhood
of $(0,0)$.
\end{proof}

\subsection{The Ricci scalar}
We introduce another auxiliary quantity
\begin{equation}\label{z}
 v=a+t(\pt a-\ps a)-b,
\end{equation}
which substantially simplifies some of the formulas and convergence arguments below. To compute the Ricci scalar, we start by computing the traces of the matrix of nonlinear connection coefficients and its square.
\begin{lem}\label{connection}
We have 
\begin{align}
    \tr{N}&=2(x\cdot y)(b-v), \label{eq:trN}\\
    \tr{N^2}  &= |y|^{2}\big(4sb^2+s(a-b-2v)^2+s(b-a)^2\notag\\
 &\quad+4ta(b-a)-8sta(\pt b-\ps b)\big). \label{eq:trNsquared}
\end{align}
\end{lem}
\begin{proof}
Differentiating $G/2=|y|^2ax+(x\cdot y)(b-a)y$
with respect to $y^i$ gives
\begin{align}
 N^j{}_i={}&2y_i ax^j+|y|^2(\vy_i a)x^j
 +x_i(b-a)y^j\notag\\
 &+(x\cdot y)[\vy_i(b-a)]y^j
 +(x\cdot y)(b-a)\delta_i{}^j. \label{eq:Nji}
\end{align}
In the same spirit as the proofs of Lemma \ref{spraylemma} and Lemma \ref{profile}, we choose an orthonormal basis $e_1,e_2,e_3$ such that
\begin{equation}
 y=|y|e_1,\qquad x=\xi e_1+\eta e_2.
\end{equation}
Then $x\cdot y=|y|\xi$, $s=\xi^2$ and $t=\eta^2$.
In this basis,
\begin{equation}
 y_i=|y|\delta_{i1},\qquad
 x_i=\xi\delta_{i1}+\eta\delta_{i2},
\end{equation}
and \eqref{vertical} becomes
\begin{equation}
 \vy_i s=\frac{2\xi\eta}{|y|}\delta_{i2},\qquad
 \vy_i t=-\frac{2\xi\eta}{|y|}\delta_{i2}.
\end{equation}
Hence for any function $f(t,s)$, we have
\begin{equation}
 \vy_i f=-\frac{2\xi\eta}{|y|}\delta_{i2}
 (\pt f-\ps f).
\end{equation}
Straightforward substitution of this identity with $f=a,b$ into \eqref{eq:Nji} yields the matrix $N=(N^j{}_i)$, with $j$ as the row index and $i$ as the column index,
\begin{equation}\label{matrix}
 N=|y|\begin{pmatrix}
 2\xi b&\eta[b-a-2s(\pt b-\ps b)]&0\\
 2\eta a&\xi[b-a-2t(\pt a-\ps a)]&0\\
 0&0&\xi(b-a)
 \end{pmatrix}.
\end{equation}
Taking the trace and using the definition \eqref{z} of $v$, we obtain
\begin{equation}
 \tr{N}
 =2(x\cdot y)[2b-a-t(\pt a-\ps a)]
 =2(x\cdot y)(b-v).
\end{equation}
Finally, squaring the matrix \eqref{matrix} and using the
identities $\xi^2=s$ and $\eta^2=t$, a straightforward calculation yields
\begin{align}
\tr{N^2}
 &= |y|^2\big(4sb^2+s[b-a-2t(\pt a-\ps a)]^2\notag\\
 &\quad+s(b-a)^2
 +4ta[b-a-2s(\pt b-\ps b)]\big).
\end{align}
By the definition \eqref{z} of $v$, we have
\begin{equation}
 b-a-2t(\pt a-\ps a)=a-b-2v.
\end{equation}
Hence
\begin{align}
\tr{N^2}
 &= |y|^{2}\big(4sb^2+s(a-b-2v)^2+s(b-a)^2\notag\\
 &\quad+4ta(b-a)-8sta(\pt b-\ps b)\big).
\end{align}
\end{proof}

\begin{prop}\label{curv}
With $a,b$ as in \eqref{a}--\eqref{b} and $v$ as in \eqref{z},
\begin{equation}\label{ric}
{\begin{aligned}
 \frac{\Ric}{|y|^2}
 ={}&6v+4s\ps v+4b+4t\ps a\\
 &+4ta(a-v)-2s\big[v^2+2bv+(a-v-b)^2\big]\\
 &+8sta(\pt v-\ps v).
\end{aligned}}
\end{equation}
Consequently, \eqref{goal} is equivalent to equating the right-hand side of
\eqref{ric} to $\Lambda(t+s)\phi^2$.
\end{prop}

\begin{proof}
Of the three terms on the right-hand side of
\eqref{trace}, we already showed that $\tr{N^2}$ is given by \eqref{eq:trNsquared}. It remains to compute $\partial_i G^i$ and $\frac{\D}{\D\sigma}\tr{N}$ and divide everything by $|y|^2$.

\emph{The divergence of the spray.}
Differentiating the expression for $G$ in \eqref{spray}
and using $\partial_i x^i=3$, we obtain
\begin{align}
 \partial_i G^i
 &=2|y|^2(3a+x^i\partial_i a)
   +2|y|^2(b-a)\notag\\
 &\quad+2(x\cdot y)y^i\partial_i(b-a).
\end{align}
From
\begin{equation}
 \partial_i s=\frac{2(x\cdot y)y_i}{|y|^2},\qquad
 \partial_i t=2x_i-\frac{2(x\cdot y)y_i}{|y|^2},
\end{equation}
we obtain
\begin{equation}
 x^i\partial_i a=2t\pt a+2s\ps a,\qquad
 y^i\partial_i(b-a)=2(x\cdot y)\ps(b-a).
\end{equation}
Substituting this in the above expression for $\partial_i G^i$ and using the definition \eqref{z} of $v$ yields
\begin{equation}
 |y|^{-2}\partial_i G^i
 =2b+4s\ps b+4(a+t\pt a) = 6b+4s\ps b+4v+4t\ps a. \label{eq:sprR}
\end{equation}

\emph{The derivative of $\tr{N}$.}
Differentiating $\tr{N}=2(x\cdot y)(b-v)$ along an
affinely parameterized geodesic, using \eqref{eq:recal}, and applying \eqref{chain} with $f=b-v$, we obtain
\begin{align}
 |y|^{-2}\frac{\D}{\D\sigma}\tr{N}
 &=2(1-2ta-2sb)(b-v)+4s\ps(b-v)\notag\\
 &\quad+8sta\big[\pt(b-v)-\ps(b-v)\big]. \label{eq:trNR}
\end{align}

\emph{The Ricci scalar.}
Substituting \eqref{eq:sprR}, \eqref{eq:trNR} and \eqref{eq:trNsquared} into
\eqref{trace}, various terms cancel, leaving
\begin{align}
 \frac{\Ric}{|y|^2}
 &=6v+4s\ps v+4b+4t\ps a\notag\\
 &\quad+4ta(a-v)\notag\\
 &\quad-s\big[4bv+(a-b-2v)^2+(b-a)^2\big]\notag\\
 &\quad+8sta(\pt v-\ps v).
\end{align}
Using the algebraic identity
\begin{equation}
 4bv+(a-b-2v)^2+(b-a)^2
 =2\big[v^2+2bv+(a-v-b)^2\big],
\end{equation}
we obtain \eqref{ric}. The final assertion of the proposition follows immediately from $F^2=|y|^2\phi^2$
and $t+s=|x|^2$.
\end{proof}

\section{Formal solution and uniqueness}

In this section, we work in the ring $\R[[t,s]]$ of formal power series. We use the Taylor series of $\Lambda$ at zero to define $\Lambda(t+s)$ formally.

\begin{defi}\label{residual}
Given $H\in\R[[t,s]]$ and interpreting all operations formally, the formulas \eqref{metric}, \eqref{h}, \eqref{K}, \eqref{a}, \eqref{b} and \eqref{z} define formal power series $\phi,u,D,a,b,v$ (in precisely this order). Define the residual
\begin{equation}\label{resform}
\begin{aligned}
 \res[H]={}&6v+4s\ps v+4b+4t\ps a+4ta(a-v)\\
 &-2s\big[v^2+2bv+(a-v-b)^2\big]+8sta(\pt v-\ps v)\\
 &-\Lambda(t+s)(1+tH)^2.
\end{aligned} 
\end{equation}
This is formally the difference between the expression \eqref{ric} for $\operatorname{Ric}/|y|^2$ and its desired value $\Lambda(t+s)(1+tH)^2$.  Our goal is to find a formal power series $H$ such that $\res[H]=0$, meaning that $[t^is^j]\res[H]=0$ for every $i,j\ge0$, where $[t^is^j]$ extracts the coefficient of $t^is^j$. If the formal power series defines a real-analytic function, this condition says precisely that the Finsler metric defined by $H$ is Einstein with the prescribed Einstein coefficient $\Lambda(|x|^2)$.
\end{defi}

Note that all expressions above are well-defined since the denominators $\phi$ and $D$
have constant coefficient one. We assign weight two to $t$
and weight one to $s$, so that the monomial $t^is^j$ has
weight $m=2i+j$. This choice of weights reveals a particularly convenient triangular structure in the Einstein condition, allowing us to construct its unique formal solution recursively.

\begin{theor}\label{formal}
There is a unique formal series
\begin{equation}
 H=\sum_{i,j\ge0}c_{ij}t^is^j
\end{equation}
satisfying $\res[H]=0$. Its coefficients are given
inductively by
\begin{align}
 c_{00}&=-\frac{\Lambda(0)}{12}, \label{constant}\\
 c_{ij}&=
 \frac{[t^is^j]\res[H_{m-1}]}
 {4(i+1)^2(j+1)(2j+3)},
 \qquad 2i+j=m, \label{rec}
\end{align}
for any $m\ge1$, where
\begin{equation}
 H_{m}:=\sum_{2i+j\leq m}c_{ij}t^is^j
\end{equation}
is the weight-$m$ truncation of $H$.
\end{theor}
\begin{proof}
We determine the coefficients of $H$ inductively, requiring at
each step that the residual $\res[H_m]$ has no terms of weight $\leq m$.

\emph{Base case ($m=0$).}
Setting $H_0=c_{00}$, the defining formulas give
\begin{equation}
 [t^0s^0]\phi=[t^0s^0]D=1,\quad
 [t^0s^0]u=c_{00},\quad
 [t^0s^0]a=-2c_{00},\quad
 [t^0s^0]b=0,\quad
 [t^0s^0]v=-2c_{00}.
\end{equation}
Thus
\begin{equation}
 [t^0s^0]\res[H_0]=-12c_{00}-\Lambda(0),
\end{equation}
which vanishes precisely when $c_{00}=-\Lambda(0)/12$.

\emph{Induction step ($m\ge1$).}
Suppose that all coefficients of weight strictly less than $m$
have been determined, and that
\begin{equation}
 [t^is^j]\res[H_{m-1}]=0
 \qquad\text{whenever }2i+j<m.
\end{equation}
We seek coefficients $c_{ij}$ of weight $m$ such that
\begin{equation}
 H_m=H_{m-1}+\sum_{2i+j=m}c_{ij}t^is^j
\end{equation}
satisfies
\begin{equation}
 [t^is^j]\res[H_m]=0
 \qquad\text{whenever }2i+j\le m.
\end{equation}
In other words, we must eliminate the residual at weight $m$
without affecting its coefficients of lower weight.

To this end, consider the effect of adding a single monomial
$ct^is^j$ of weight $m=2i+j$ to an arbitrary formal series $H$.
Write $\Delta f$ for the resulting change in any quantity $f$.
Throughout the following calculation, we write $f\equiv g$
if $f$ and $g$ agree in all coefficients of weight at most $m$. Our starting point is that $\Delta H = ct^is^j$.

The operators $t\pt$ and $s\ps$ preserve weight and multiply
$t^is^j$ by $i$ and $j$, respectively, whereas $t\ps$ raises
weight by one. Thus, from $u=H+t\pt H-t\ps H$, we obtain
\begin{equation}
 \Delta u\equiv(i+1)ct^is^j.
\end{equation}

Since multiplication by $t$ or $s$ raises weight, the changes in
\begin{equation}
 \phi=1+tH,\qquad D=\phi+2(s-t)u+4st(\pt u-\ps u)
\end{equation}
have weight strictly greater than $m$. Hence
\begin{equation}
 \Delta\phi\equiv0,\qquad \Delta D\equiv0.
\end{equation}
Note that in general, if $g$ has constant coefficient one,
$\Delta g\equiv0$, and the weight-$(m-1)$ truncation
of $\Delta f$ vanishes, then
\begin{align}
 \Delta\left(\frac{f}{g}\right)
 =\frac{f+\Delta f}{g+\Delta g}-\frac{f}{g} \equiv\frac{\Delta f}{g}
 \equiv\Delta f.
\end{align}
The last equivalence follows since $g^{-1}-1$ contains
only terms of positive weight.
Since $D$ has constant coefficient one and $\Delta D\equiv 0$, the formula
\begin{equation}
 a=-\frac{t\ps H+2u+2s\ps u}{D}
\end{equation}
thus gives
\begin{equation}
 \Delta a \equiv -\Delta(t\ps H+2u+2s\ps u) 
 \equiv-2(\Delta u+s\ps\Delta u)
 \equiv-2(i+1)(j+1)ct^is^j.
\end{equation}
Similarly, the formula
\begin{equation}
 b=\frac{t\ps H+2tau}{\phi},
\end{equation}
gives $\Delta b\equiv \Delta(t\ps H+2tau) \equiv 0 $, since all changes have weight strictly greater than $m$. Consequently, from
$v=a+t\pt a-t\ps a-b$ we obtain
\begin{equation}
 \Delta v
 \equiv(1+t\pt)\Delta a
 \equiv-2(i+1)^2(j+1)ct^is^j.
\end{equation}

In the residual \eqref{resform}, only the terms $6v+4s\ps v$
contribute to the change through weight $m$. All other changes
have strictly greater weight, since they either involve
$\Delta b$, contain a factor $t$ or $s$, or involve the
weight-raising operator $t\ps$. In particular, the change in
$\Lambda(t+s)\phi^2$ has weight at least $m+2$.
It follows that
\begin{equation}
 \Delta\res
 \equiv(6+4s\ps)\Delta v
 \equiv-4(i+1)^2(j+1)(2j+3)ct^is^j.
\end{equation}

Thus adding a monomial of weight $m$ leaves all residual
coefficients of lower weight unchanged and affects only the
coefficient of that same monomial at weight $m$. In other words, the weight-$m$ truncation of $\res[H]$ depends only on $H_m$.
Applying this calculation successively to each monomial in
$H_m-H_{m-1}$, we obtain, for every $2i+j=m$,
\begin{equation}
 [t^is^j]\res[H_m]
 =
 [t^is^j]\res[H_{m-1}]
 -4(i+1)^2(j+1)(2j+3)c_{ij}.
\end{equation}
This expression vanishes precisely when $c_{ij}$ is given by \eqref{rec}. The coefficients of lower weight remain zero by the induction
hypothesis. This completes the induction.

The recursively determined coefficients define a formal series
$H$ with weight-$m$ truncations $H_m$. As observed above, the weight-$m$ truncation of $\res[H]$ depends only on $H_m$. Therefore
\begin{equation}
 [t^is^j]\res[H]
 =[t^is^j]\res[H_{2i+j}]=0
\end{equation}
for every $i,j\ge0$, proving existence.

Finally, any formal solution must satisfy the same base case
and recursion, since its coefficients of weight $m$ are uniquely
determined by those of strictly lower weight. Hence the formal
solution is unique.
\end{proof}

\section{Integral identities for the formal solution}
Let $H$ be the formal solution of Theorem~\ref{formal}.
To establish its convergence, we introduce two auxiliary
series corresponding to the combinations of derivatives
appearing in \eqref{a} and \eqref{resform}, respectively:
\begin{equation}\label{UV}
 U=u+s\ps u,\qquad V=3v+2s\ps v.
\end{equation}
These quantities will play a central role in the proof of convergence. The following integral operators allow us to recover
$u,v,H$ from $U,V$.
\begin{defi}
Define the integral operators
\begin{align}
 \IntOp_1 f(t,s)&=\int_0^1 f(t,\tau s)\,d\tau,\\
 \IntOp_2 f(t,s)&=\int_0^1 \tau^2 f(t,\tau^2s)\,d\tau,\\
 \IntOp_3 f(t,s)&=\int_0^1 f(\tau t,s+(1-\tau)t)\,d\tau.
\end{align}
For formal series, the integrals are understood termwise.
\end{defi}

\begin{lem}\label{inverses}
For every formal power series $f$, we have
\begin{align}
 (1+s\ps)\IntOp_1 f&=\IntOp_1(1+s\ps)f=f,\\
 (3+2s\ps)\IntOp_2 f&=\IntOp_2(3+2s\ps)f=f,\\
 \IntOp_3[1+t(\pt-\ps)]f&=f.
\end{align}
In particular,
\begin{equation}
 u=\IntOp_1 U,\qquad v=\IntOp_2 V,\qquad H=\IntOp_3 u.\label{eq:inv}
\end{equation}
\end{lem}
\begin{proof}
To establish the first two inverse relations, we consider the action of the operators on monomials $t^is^j$. We have
\begin{align}
 (1+s\ps)(t^is^j)&=(j+1)t^is^j,\\
 (3+2s\ps)(t^is^j)&=(2j+3)t^is^j.
\end{align}
The integral operators act on the same monomials by
\begin{align}
 \IntOp_1(t^is^j)
 &=t^is^j\int_0^1\tau^j\,d\tau
 =\frac{t^is^j}{j+1}, \label{eq:mon_mult1}\\
 \IntOp_2(t^is^j)
 &=t^is^j\int_0^1\tau^{2j+2}\,d\tau
 =\frac{t^is^j}{2j+3}. \label{eq:mon_mult2}
\end{align}
This immediately gives the first two inverse relations. For the third operator, setting $\gamma(\tau)=(\tau t,s+(1-\tau)t)$, we have
\begin{align}
 \frac{d}{d\tau}\big[\tau f(\gamma(\tau))\big]
 &=f(\gamma(\tau))+\tau t(\pt f-\ps f)(\gamma(\tau)).
\end{align}
Integrating from $0$ to $1$ yields
\begin{equation}
 f=\IntOp_3[1+t(\pt-\ps)]f.
\end{equation}
The identities $u=\IntOp_1 U$, $v=\IntOp_2 V$ and
$H=\IntOp_3 u$ now follow from \eqref{UV} and \eqref{h}.
\end{proof}

\begin{lem}\label{reconstruct}
The spray coefficients $a,b$ can be recovered from $u,v$.
Specifically, with $H=\IntOp_3 u$ and $\phi=1+tH$,
we have
\begin{equation}\label{recover}
 a=\phi^2\IntOp_3\left(\frac{v}{\phi^2}
 +\frac{t\ps H}{\phi^3}\right).
\end{equation}
This subsequently determines $b$ via \eqref{b}.
\end{lem}
\begin{proof}
By Lemma~\ref{inverses}, we have $H=\IntOp_3 u$.
The defining relations for $v$ and $b$ read
\begin{equation}
 a+t(\pt a-\ps a)=v+b,\qquad
 b=\frac{t\ps H+2tau}{\phi}.
\end{equation}
Substituting the second equation into the first and using
$u=\pt\phi-\ps\phi$, we obtain
\begin{equation}
\begin{aligned}
 [1+t(\pt-\ps)]\left(\frac{a}{\phi^2}\right)
 &=\frac{a+t(\pt a-\ps a)}{\phi^2}
   -\frac{2tau}{\phi^3}\\
 &=\frac{v}{\phi^2}+\frac{t\ps H}{\phi^3}.
\end{aligned}
\end{equation}
Applying $\IntOp_3$ to both sides and using
Lemma~\ref{inverses} yields \eqref{recover}.
\end{proof}

\begin{prop}\label{identities}
The series $U,V$ defined in \eqref{UV} have constant coefficients
\begin{equation}
 [t^0s^0]U=-\frac{\Lambda(0)}{12},\qquad [t^0s^0]V=\frac{\Lambda(0)}2
\end{equation}
and satisfy
\begin{align}
 U={}&-\tfrac12(aD+t\ps H),\label{ueq}\\
 V={}&\tfrac12\Lambda(t+s)\phi^2-2b-2t\ps a-2ta(a-v)\notag\\
 &+s\big[v^2+2bv+(a-v-b)^2\big]-4sta(\pt v-\ps v).\label{veq}
\end{align}
Conversely, given $U,V$, we can recover $u,v,H,\phi$
using $u=\IntOp_1 U$, $v=\IntOp_2 V$, $H=\IntOp_3 u$ and $\phi=1+tH$.
The remaining quantities $D,a,b$ are then determined by
\eqref{K}, \eqref{recover} and \eqref{b}, respectively.
\end{prop}
\begin{proof}
From \eqref{constant} and \eqref{h} we have $[t^0s^0]u=-\Lambda(0)/12$.
Equations \eqref{a}, \eqref{b} and \eqref{z} give $[t^0s^0]a=-2[t^0s^0]u$,
$[t^0s^0]b=0$ and $[t^0s^0]v=[t^0s^0]a$. Thus  \eqref{UV}
gives the stated constant values. Equation \eqref{ueq} is just a rearrangement of
\eqref{a}, which reads 
\begin{align}
 a&=-\frac{t\ps H+2U}{D}.
\end{align}
Similarly, \eqref{veq} is just a rearrangement of the equation $\res[H]=0$, which can be written as
\begin{equation}
\begin{aligned}
 0 = \res[H]={}&2V+4b+4t\ps a+4ta(a-v)\\
 &-2s\big[v^2+2bv+(a-v-b)^2\big]+8sta(\pt v-\ps v)\\
 &-\Lambda(t+s)\phi^2,
\end{aligned} 
\end{equation}
using the definition \eqref{resform} of the residual. Finally, the reconstruction of the other quantities follows from Lemma~\ref{inverses} and Lemma~\ref{reconstruct}.
\end{proof}

\section{Convergence of the formal solution}

Next, we turn to the convergence of the formal solution of
Theorem~\ref{formal}. Whereas the recursion was ordered by weight $2i+j$, the estimates below are based on ordinary degree $i+j$, which all three integral operators preserve. 

The idea is to dominate the absolute coefficients of a
formal power series in $t,s$ by those of a series of the form
\begin{equation}
 Y(At+s)=\sum_{n\geq0}c_n(At+s)^n,
\end{equation}
where the $c_n$ are nonnegative and $A>1$. The reason for introducing the parameter $A$ is that it allows us to control the operator $t\ps\IntOp_3$, which will be used below to estimate $t\ps H$ and $t\ps a$.

Indeed, by definition of $\IntOp_3$,
\begin{align}
 \IntOp_3[Y(At+s)]
 =\int_0^1Y\big(s+(1+(A-1)\tau)t\big)\,d\tau. \label{eq:integral}
\end{align}
Inside this integral, applying $t\ps$ is equivalent to
differentiating with respect to $\tau$ and dividing by $A-1$.
Hence
\begin{equation}\label{small}
 t\ps\IntOp_3[Y(At+s)]
 =\frac{Y(At+s)-Y(t+s)}{A-1}.
\end{equation}
Since $Y$ has nonnegative coefficients, every coefficient
of this expression is bounded above by the corresponding
coefficient of $Y(At+s)/(A-1)$. By choosing $A$ sufficiently
large, we can make the factor $1/(A-1)$ as small as
desired. For the estimates below, $A=16$ will suffice. We thus have the coefficientwise inequality
\begin{equation}\label{small2}
 t\ps\IntOp_3[Y(16t+s)]
 \leq \frac{1}{15}Y(16t+s).
\end{equation}
Because $1+15\tau\le16$ in \eqref{eq:integral}, we similarly have the coefficientwise inequality
\begin{equation}\label{small3}
\IntOp_3[Y(16t+s)]
 \leq Y(16t+s).
\end{equation}
We now explain how to associate such a one-variable series $Y$
with a given formal series $f=\sum_{i,j\ge0}f_{ij}t^is^j$. Consider, for instance, the terms of degree two in $f$,
\begin{equation}
 f_{20}t^2+f_{11}ts+f_{02}s^2.
\end{equation}
We seek a $c_2\geq0$ such that
each coefficient of
\begin{equation}
 c_2(16t+s)^2=c_2(256t^2+32ts+s^2)
\end{equation}
is larger than or equal to the absolute value of the
corresponding coefficient of $f$. This amounts to requiring
\begin{equation}
 |f_{20}|\le256c_2,\qquad
 |f_{11}|\le32c_2,\qquad
 |f_{02}|\le c_2,
\end{equation}
which yields a unique smallest $c_2\geq0$. This construction can be repeated for every degree $n$. This yields a series $Y(16t+s)=\sum_{n\geq0}c_n(16t+s)^n$ with the desired property, motivating the following definition.

\begin{defi}\label{majorant}
Write $f\preceq g$ if $|f_{ij}|\le g_{ij}$ for every $i,j$. For $n\ge0$, let $m_n(f)$ be the smallest
number $c_n$ such that
\begin{equation}
 \sum_{i+j=n}f_{ij}t^is^j\preceq c_n(16t+s)^n .
\end{equation}
As explained above, such $c_n$ always exists for every $n$. Writing $z=16t+s$, we have $f\preceq Y_f(z)$, where
$Y_f(z)=\sum_{n\ge0}m_n(f)z^n$.
Finally, for every integer $N\ge0$ and real number
$r\ge0$, define
\begin{equation}
 \norm f=\sum_{n=0}^{N}m_n(f)r^n .
\end{equation}
\end{defi}
If, for some $r>0$, the quantities $\norm f$ are bounded
independently of $N$, then, since the coefficients of $Y_f$
are nonnegative, the series $Y_f(r)$ converges and hence
$f$ converges absolutely for $16|t|+|s|\le r$. Our aim is to establish such a bound for $f=H$, proving its convergence.
\begin{lem}\label{basic}
For all formal series $f,g$, integers $N\geq0$
and real numbers $r\geq0$, we have
\begin{equation}
 \norm{f+g}\le\norm f+\norm g,\qquad
 \norm{fg}\le\norm f\,\norm g.
\end{equation}
Moreover,
\[
 \norm 1=1,\qquad
 \norm t,\norm s,\norm{t+s},\norm{s-t},\norm{16t+s}\le r.
\]
If $g$ has zero constant coefficient and $\norm g<1$, then
$\norm{(1-g)^{-1}}\le (1-\norm g)^{-1}$.
If $\lim_{N\to\infty}\norm f<\infty$ for some $r>0$,
then $f$ converges absolutely on $16|t|+|s|\le r$.
\end{lem}
\begin{proof}
For the sum, we have
\begin{equation}
 m_n(f+g)\le m_n(f)+m_n(g),
\end{equation}
and hence $\norm{f+g}\le\norm f+\norm g$.

For the product, since $f\preceq Y_f(z)$ and
$g\preceq Y_g(z)$, the Cauchy product formula gives
\begin{equation}
 fg\preceq Y_f(z)Y_g(z)
 =\sum_{n\ge0}\left(\sum_{\ell=0}^n
 m_\ell(f)m_{n-\ell}(g)\right)z^n.
\end{equation}
By definition of $m_n(fg)$, it follows that
\begin{equation}
 m_n(fg)\le\sum_{\ell=0}^n m_\ell(f)m_{n-\ell}(g).
\end{equation}
Consequently, summing over $n\le N$ gives
\begin{equation}
 \norm{fg}
 \le\sum_{n=0}^N\sum_{\ell=0}^n
 m_\ell(f)m_{n-\ell}(g)r^n
 \le\norm f\,\norm g.
\end{equation}

The estimates $\norm 1=1$ and $\norm t,\norm s,\norm{t+s},\norm{s-t},\norm{16t+s}\le r$ are immediate.

Next, since $g$ has zero constant coefficient, every term of
$g^\ell$ has degree at least $\ell$. Consequently, the formal
identity
\begin{equation}
 (1-g)^{-1}=\sum_{\ell\ge0}g^\ell
\end{equation}
implies that $(1-g)^{-1}$ and $\sum_{\ell=0}^N g^\ell$ have
the same coefficients up to degree $N$. Using the
sum and product estimates established above, we obtain
\begin{equation}
 \norm{(1-g)^{-1}}
 =\norm{\sum_{\ell=0}^N g^\ell}
 \le\sum_{\ell=0}^N\norm {g^\ell}
 \le\sum_{\ell=0}^N(\norm g)^\ell
 \le\frac{1}{1-\norm g},
\end{equation}
where the last inequality follows from $\norm g<1$.

Finally, for $16|t|+|s|\le r$,
\begin{equation}
 \sum_{i+j\le N}|f_{ij}|\,|t|^i|s|^j
 \le\sum_{n=0}^{N}m_n(f)(16|t|+|s|)^n\le\norm f .
\end{equation}
Thus, if $\lim_{N\to\infty}\norm f<\infty$, the partial
sums on the left-hand side are bounded and nondecreasing,
so $f$ converges absolutely for these values of $t,s$.
\end{proof}

\begin{lem}\label{est}
For every $N\ge0$ and $r\ge0$ we have
\begin{equation}\label{I3bound}
 \norm{\IntOp_3 f}\le\norm f,\qquad
 \norm{t\ps\IntOp_3 f}\le\tfrac1{15}\norm f .
\end{equation}
\begin{align}
 \norm{\IntOp_1 f}\le\norm f,\qquad
 \norm{\IntOp_2 f}\le\tfrac13\norm f.\label{eq:norm_estimates_line_2}
\end{align}
\begin{equation}\label{Ibound}
 \norm{st(\pt-\ps)\IntOp_\ell f}\le 2r\norm f
 \qquad(\ell=1,2).
\end{equation}
\end{lem}
\begin{proof}
First, observe that $f\preceq g$ implies
$m_n(f)\le m_n(g)$ for every $n$ and hence
$\norm f\le\norm g$. Moreover, writing $Y=Y_f$, we have
$\norm{Y(16t+s)}=\norm f$ by construction.

Both $\IntOp_3$ and $t\ps\IntOp_3$ send monomials to
polynomials with nonnegative coefficients. Since
$f\preceq Y(16t+s)$ and using \eqref{small3}, it follows that
\begin{equation}
 \IntOp_3 f\preceq\IntOp_3[Y(16t+s)]
 \preceq Y(16t+s),
\end{equation}
Similarly, by
\eqref{small2},
\begin{equation}
 t\ps\IntOp_3 f
 \preceq t\ps\IntOp_3[Y(16t+s)]
 \preceq\frac1{15}Y(16t+s).
\end{equation}
This gives both estimates in \eqref{I3bound}.

The monomial multipliers \eqref{eq:mon_mult1},\eqref{eq:mon_mult2} in the proof of Lemma~\ref{inverses} imply
\begin{equation}
 \IntOp_1 f\preceq Y(16t+s),\qquad
 \IntOp_2 f\preceq\tfrac13 Y(16t+s),
\end{equation}
giving the estimates \eqref{eq:norm_estimates_line_2}.

To establish \eqref{Ibound}, we first estimate
$st\pt\IntOp_1 f$ and $st\ps\IntOp_1 f$ separately.
We have
\begin{equation}
\begin{aligned}
 st\pt\IntOp_1[Y(16t+s)]
 &=16t\int_0^1 sY'(16t+\tau s)\,d\tau\\
 &=16t\big[Y(16t+s)-Y(16t)\big],\\
 st\ps\IntOp_1[Y(16t+s)]
 &=t\big[Y(16t+s)-\IntOp_1[Y(16t+s)]\big].
\end{aligned}
\end{equation}
The last equality follows from $(1+s\ps)\IntOp_1 f=f$, i.e. Lemma \ref{inverses}.
Both expressions have nonnegative coefficients and are
dominated coefficientwise by $(16t+s)Y(16t+s)$.
Consequently,
\begin{equation}
\begin{aligned}
 st\pt\IntOp_1 f&\preceq (16t+s)Y(16t+s),\\
 st\ps\IntOp_1 f&\preceq (16t+s)Y(16t+s).
\end{aligned}
\end{equation}
Recalling the action \eqref{eq:mon_mult1},\eqref{eq:mon_mult2} of $\IntOp_1$ and $\IntOp_2$ on monomials and observing that $1/(2j+3)\le1/(j+1)$, we conclude that the estimates above also hold with $\IntOp_1$ replaced by $\IntOp_2$. It follows from the triangle inequality that
\begin{equation}
 st(\pt-\ps)\IntOp_\ell f
 \preceq 2(16t+s)Y(16t+s)
 \qquad(\ell=1,2).
\end{equation}
Using Lemma~\ref{basic}, we obtain
\begin{equation}
\begin{aligned}
 \norm{st(\pt-\ps)\IntOp_\ell f}
 &\le 2\norm{(16t+s)Y(16t+s)}\\
 &\le 2\norm{16t+s}\norm{Y(16t+s)}\\
 &\le 2r\norm f,
\end{aligned}
\end{equation}
which proves \eqref{Ibound}.
\end{proof}
To establish uniform bounds for $H$, we first establish
such bounds for the auxiliary series $U$ and $V$ introduced in \eqref{UV}.
The following result shows that, for sufficiently small $r$, the
assumption that $\norm U$ and $\norm V$ are both bounded
by a constant $C$ implies that both are strictly smaller
than $C$. Since $\norm U$ and $\norm V$ are continuous
functions of $r$ for each fixed $N$ and are strictly
smaller than $C$ at $r=0$, this implies that neither can reach $C$ even when $r$ varies near $0$.

\begin{lem}\label{uniform}
Let $C=1+2|\Lambda(0)|$. There exists $r_0>0$ such that for every
integer $N\ge0$ and every $0\le r\le r_0$, the simultaneous bounds
\begin{equation}
 \norm{U}\le C,\qquad \norm{V}\le C
\end{equation}
imply
\begin{equation}
 \norm{U}<C,\qquad \norm{V}<C.
\end{equation}
\end{lem}
\begin{proof}
The idea of the proof is to start from the assumed bounds on
$U$ and $V$ and use the inverse relations~\eqref{eq:inv}
together with the estimates of Lemma~\ref{est} to obtain bounds
on $u,v,H$, and subsequently on $a,b$ via \eqref{recover}
and \eqref{b}. Substituting these estimates back into
\eqref{ueq} and \eqref{veq} yields strictly improved bounds
on $U$ and $V$.

Throughout this proof, $\mathcal O(r)$ denotes any quantity bounded in absolute value by a constant times $r$ for sufficiently small $r\ge0$, where both the constant and the range of admissible $r$
are independent of $N$. 

By Lemma~\ref{inverses}, we have
\begin{equation}
 u=\IntOp_1 U,\qquad v=\IntOp_2 V,\qquad
 H=\IntOp_3 u.
\end{equation}
Applying Lemma~\ref{est} and using the assumed bounds
on $U,V$, we obtain
\begin{equation}
 \norm u,\norm H\le C,\qquad
 \norm v\le C/3,\qquad
 \norm{t\ps H}\le C/15.
\end{equation}
Moreover, $\norm{st(\pt u-\ps u)},\norm{st(\pt v-\ps v)}=\mathcal O(r)$ by \eqref{Ibound}.
Since $\phi=1+tH$, Lemma~\ref{basic} gives
\begin{equation}
 \norm{\phi-1}=\norm{tH}
 \le\norm t\,\norm H
 \le rC=\mathcal O(r).
\end{equation}
By Lemma~\ref{basic}, we have
\begin{equation}
 \norm\phi\le 1+\norm{\phi-1}=1+\mathcal O(r).
\end{equation}
Since $\phi$ has constant coefficient one, the inverse
estimate in the same lemma gives, for sufficiently small $r$,
\begin{equation}
 \norm{\phi^{-1}}
 \le\frac{1}{1-\norm{\phi-1}}=1+\mathcal O(r).
\end{equation}
Repeated application of the product estimate therefore yields
$\norm{\phi^\ell}\le 1+\mathcal O(r)$ for every fixed integer $\ell$. Similarly, since $D=\phi+2(s-t)u+4st(\pt u-\ps u)$, we have 
\begin{equation}
 \norm{D-1}=\mathcal O(r),\qquad \norm{D} \leq 1+\mathcal O(r)
\end{equation}
By the estimates above,
\begin{equation}
 \norm{\frac{v}{\phi^2}+\frac{t\ps H}{\phi^3}}
 \le \frac C3+\frac C{15}+\mathcal O(r)
 \le \frac C2+\mathcal O(r).
\end{equation}
Using \eqref{recover} and \eqref{I3bound}, we obtain
\begin{equation}
 \norm a\le C/2+\mathcal O(r),\qquad
 \norm{t\ps\left(\frac a{\phi^2}\right)}
 \le \frac{1}{15}\norm{\frac{v}{\phi^2}+\frac{t\ps H}{\phi^3}}\leq C/30+\mathcal O(r).
\end{equation}
Since $t\ps\phi=t(t\ps H)$, we have $\norm{t\ps\phi}=\mathcal O(r)$.
Differentiating $a=\phi^2(a/\phi^2)$ gives
\begin{equation}
 t\ps a
 =\frac{2a}{\phi}t\ps\phi
 +\phi^2 t\ps\left(\frac a{\phi^2}\right).
\end{equation}
The first term has bound $\mathcal O(r)$. Using the bound for the second term, we obtain
\begin{equation}
 \norm{t\ps a}\le C/30+\mathcal O(r).
\end{equation}
Then the definition \eqref{b} of $b$ yields
\begin{align}
    \norm b\le C/15+\mathcal O(r).
\end{align}
Equation \eqref{ueq} gives
\begin{equation}
 \norm{U}\le\tfrac12\left(\frac C2+\frac C{15}\right)+\mathcal O(r) \le \frac{C}{2} + \mathcal O(r).
\end{equation}
For $V$, consider \eqref{veq}. All terms other than
$\tfrac12\Lambda(t+s)\phi^2$, $-2b$ and $-2t\ps a$ have bound $\mathcal O(r)$, since they contain a factor $t$, $s$, or $st(\pt v-\ps v)$ and all remaining factors are bounded.
Writing $\Lambda(\xi)=\sum_{n\ge0}\lambda_n\xi^n$, we have
$m_n(\Lambda(t+s))=|\lambda_n|$ directly from the definition
of $m_n$. Hence
\begin{equation}
 \norm{\Lambda(t+s)}
 =|\Lambda(0)|+r\sum_{n=1}^N|\lambda_n|r^{n-1}.
\end{equation}
By analyticity of $\Lambda$, the sum on the right is bounded
independently of $N$ for sufficiently small $r$. Consequently,
\begin{equation}
 \norm{\Lambda(t+s)}\le|\Lambda(0)|+\mathcal O(r).
\end{equation}
Hence
\begin{equation}
 \norm{V}
 \le \frac{|\Lambda(0)|}{2}
 +\frac{2C}{15}+\frac{2C}{30}+\mathcal O(r)
 =\frac{|\Lambda(0)|}{2}+\frac C5+\mathcal O(r)\leq \frac C2+\mathcal O(r),
\end{equation}
where we have used $|\Lambda(0)|/2\le C/4$ in the last step. Hence there exists $r_0>0$, independent of $N$, such that both $\norm{U}$ and $\norm{V}$ are strictly less than $C$ for $0\le r\le r_0$.
\end{proof}

\begin{theor}\label{analytic}
The series $H$ of Theorem~\ref{formal} converges to a real-analytic
function on a neighborhood of $(0,0)$ satisfying
\begin{equation}
 \res[H](t,s)=0
\end{equation}
at every point, with the derivatives in \eqref{resform} interpreted
as ordinary partial derivatives of the resulting functions.
\end{theor}
\begin{proof}
Fix $N$ and let $r_0>0$ be as in Lemma \ref{uniform}. The two polynomials $r\mapsto\norm{U}$ and $r\mapsto\norm{V}$
have values $|\Lambda(0)|/12$ and $|\Lambda(0)|/2$ at zero by
Proposition~\ref{identities}. Both values are strictly below $C$.
If either polynomial reached $C$ on $[0,r_0]$, then at the first such
point both would be at most $C$ and one would equal $C$.
Lemma~\ref{uniform} would make both strictly smaller than $C$,
a contradiction. Thus $\norm{U},\norm{V}<C$ throughout $[0,r_0]$
for every $N$.

At $r=r_0$, Lemma~\ref{est} gives the same uniform bound for
$H=\IntOp_3\IntOp_1 U$. Hence Lemma~\ref{basic} implies $H$ converges absolutely on $16|t|+|s|\le r_0$ and thus $H$ is real-analytic on $16|t|+|s|< r_0$. By Lemma \ref{spraylemma}, this implies that $a,b$ are real-analytic functions of $(t,s)$ near $(0,0)$, and hence so are $v$, defined by \eqref{z}, and the residual $\res[H]$ defined by
\eqref{resform}. The Taylor series of this residual at $(0,0)$ is precisely the formal residual of Definition~\ref{residual}, whose coefficients
all vanish by Theorem~\ref{formal}. By real analyticity, the residual therefore vanishes identically near $(0,0)$.

\end{proof}

\section{Proofs of the main results}

All ingredients are now in place to prove our main results. 

\begin{proof}[Proof of Theorem~\ref{main}]
Let $H$ be the real-analytic function given by Theorem~\ref{analytic}
and define $F$ by \eqref{metric}. By Lemma~\ref{profile}, there exists
$\rho>0$ such that $F$ is a reversible, real-analytic, spherically
symmetric Finsler metric satisfying~\eqref{dist} on $B_\rho(0)\subset\R^3$.

By Theorem~\ref{analytic}, the identity $\res[H](t,s)=0$ holds for $(t,s)$ in a neighborhood of $(0,0)$. By shrinking $\rho$ if necessary, we may assume that $\res[H](t,s)=0$ holds for all $(t,s)$ arising from $x\in B_\rho(0)$ and $y\ne0$ via \eqref{ws}.

By Proposition~\ref{curv} and the definition \eqref{resform}
of the residual $\res[H](t,s)$, we have
\begin{equation}
 0=\res[H](t,s)
 =\frac{\Ric(x,y)}{|y|^2}-\Lambda(t+s)\phi(t,s)^2
\end{equation}
for all such $x,y$. Using $t+s=|x|^2$ and $F(x,y)=|y|\phi(t,s)$, we conclude that
\begin{equation}
 \Ric(x,y)=\Lambda(|x|^2)F(x,y)^2
 \qquad (|x|<\rho,\ y\ne0).
\end{equation}
This proves existence.

Now let $\widetilde F$ be any other metric satisfying the hypotheses
of Theorem~\ref{main} for the same $\Lambda$. By Lemma~\ref{profile},
$\widetilde F$ has the form~\eqref{metric} with a real-analytic
function $\widetilde H$ in place of $H$.
By Proposition~\ref{curv} and the definition \eqref{resform} of the residual $\res[\widetilde H](t,s)$, the latter satisfies $\res[\widetilde H](t,s)=0$ for all sufficiently small $t,s\ge0$. Since $\res[\widetilde H]$ is real-analytic in $(t,s)$, this implies that its Taylor series at $(0,0)$ vanishes identically. Hence the Taylor series of $\widetilde H$  at $(0,0)$ is a formal solution of the equation $\res[H]=0$. By the uniqueness statement of Theorem~\ref{formal},
$H$ and $\widetilde H$ have identical Taylor series at $(0,0)$.
By analyticity they agree near $(0,0)$, so $\widetilde F=F$ near
the origin, proving uniqueness.

To prove the final classification claim, let $F$ be any
reversible, real-analytic, spherically symmetric Einstein
Finsler metric. By Lemma~\ref{radial}, we may change
coordinates, preserving the centre,  such that the distance from
the centre is given by $|x|$. Its Einstein coefficient $\lambda$
is real-analytic, since
\begin{equation}
 \lambda(x)=\frac{\Ric(x,y)}{F(x,y)^2}
\end{equation}
for any fixed $y\ne0$. Moreover, by spherical symmetry,
$\lambda(x)$ depends only on $|x|$ and can therefore be
reconstructed from $r\mapsto\lambda(re_1)$, which is even
and real-analytic and hence admits a convergent Taylor
expansion in $r^2$. Consequently, there exists a real-analytic
function $\Lambda$ near zero such that
$\lambda(x)=\Lambda(|x|^2)$.

If two such metrics have the same function $\Lambda$ near
zero, then by the uniqueness just proved, they agree near the
origin in these coordinates. They are therefore
locally isometric by a centre-preserving isometry.
Conversely, any centre-preserving local isometry preserves
both the distance from the centre and the Einstein coefficient.
The corresponding functions $\Lambda$ thus agree for all
sufficiently small nonnegative arguments and hence, by
analyticity, on a neighborhood of zero. This completes
the classification.
\end{proof}

\begin{proof}[Proof of Corollary~\ref{spaceforms}]
If $F$ is Riemannian, the classical Ricci--Schur lemma implies
that $\Lambda$ is constant near zero. Conversely, suppose
$\Lambda\equiv\lambda$. The Riemannian metric
\[
 F_0(x,y)=\frac{|y|}{1+\frac{\lambda}{8}|x|^2}
\]
has constant sectional curvature $\lambda/2$ and is clearly
real-analytic and spherically symmetric near the origin.
By Lemma~\ref{radial}, it admits local coordinates preserving
spherical symmetry in which the normalization
\eqref{dist} holds. In these coordinates it satisfies
all the conditions of Theorem~\ref{main}. By uniqueness,
$F=F_0$ in the normalized coordinates near the origin.
\end{proof}

\section{A concrete example}

\begin{ex}\label{example}
Consider the metric corresponding to the nonconstant Einstein
coefficient $\Lambda(\xi)=\xi$, so that
\begin{equation}
 \Ric(x,y)=|x|^2F(x,y)^2.
\end{equation}
This concrete example shows that the Ricci--Schur lemma does not generalize to regular Finsler metrics. Indeed, $F$ is an analytic, reversible, spherically symmetric Finsler metric regular on the slit tangent bundle. Now write 
\begin{equation}
 H=\sum_{i,j\ge0}c_{ij}t^is^j.
\end{equation}
We will compute the first couple of terms in the power series explicitly. By \eqref{constant}, we have $c_{00}=0$ and hence \eqref{resform} yields
$\res[H_0] = \res[c_{00}]=-(t+s)$. Next, the weight-$1$ truncation of $H$ is given by $H_1 = c_{00}+c_{01}s = c_{01}s$. Applying the recursion formula
\eqref{rec}, we obtain
\begin{equation}
 c_{01}=-\frac{1}{40}.
\end{equation}
To determine $c_{10}$, which is part of the weight-$2$ truncation $H_2$ of $H$, we substitute $H_1=-s/40$ into
\eqref{resform}. This calculation is somewhat lengthy but straightforward and gives
\begin{equation}
 \res\left[H_1\right]
 =-\frac{29t}{20}+\mathcal O((|t|+|s|)^2).
\end{equation}
Applying \eqref{rec} again,
we obtain
\begin{equation}
c_{10}=\frac{-29/20}{4\cdot 2^2\cdot 1\cdot 3} = -\frac{29}{960}.
\end{equation}
Consequently,
\begin{equation}
 H(t,s)=-\frac{s}{40}-\frac{29t}{960}
 +\mathcal O((|t|+|s|)^2).
\end{equation}
Substituting this expression into \eqref{metric} yields
\begin{equation}
 F^2(x,y)={}|y|^2-\frac{29}{480}|x|^4|y|^2
 +\frac{17}{240}|x|^2(x\cdot y)^2
 -\frac{1}{96}\frac{(x\cdot y)^4}{|y|^2}
 +\mathcal O(|x|^6|y|^2).
\end{equation}
\end{ex}

\section*{Use of AI}

ChatGPT (OpenAI; GPT-6.2 and Astra) was used to assist
in the development, verification and presentation of the
mathematical arguments. The authors take full responsibility
for the content of the manuscript and the correctness
of its results.

\end{document}